\documentclass[a4paper,reqno]{amsart}
\usepackage[english]{babel}
\usepackage{amsmath,amsthm,amssymb,amsfonts}

\usepackage{enumitem}
\setlist[enumerate]{leftmargin=*}
\setlist[itemize]{leftmargin=*}

\usepackage{hyperref}
\hypersetup{colorlinks = true, urlcolor = magenta, linkcolor = blue, citecolor = red}

\newtheorem{thm}{Theorem}[section]
\newtheorem{prp}[thm]{Proposition}
\newtheorem{lem}[thm]{Lemma}

\theoremstyle{definition}

\numberwithin{equation}{section}

\newcommand\ringring[1]{%
  {
   \mathop{\kern0pt #1}\limits^{
     \vbox to-1.85ex{
       \kern-2ex 
       \hbox to 0pt{\hss\normalfont\kern.1em \r{}\kern-.45em \r{}\hss}%
       \vss 
     }
   }
  }
}

\newcommand{\Mthr}{\varsigma_{\mathrm{mult}}}
\newcommand{\Wthr}{\varsigma_{\mathrm{wave}}}

\newcommand{\lie}{\mathfrak}

\newcommand{\RR}{\mathbb{R}}
\newcommand{\CC}{\mathbb{C}}

\newcommand{\NN}{\mathbb{N}}

\newcommand{\opL}{\mathcal{L}}

\newcommand{\Rpos}{\RR^+}

\newcommand{\crt}{\mathrm{cr}}

\newcommand{\defeq}{\mathrel{:=}}

\newcommand{\bx}{\boldsymbol{x}}
\newcommand{\bxi}{\boldsymbol{\xi}}
\newcommand{\bta}{\boldsymbol{\eta}}

\newcommand{\by}{\boldsymbol{y}}

\newcommand{\rI}{\mathrm{I}}
\newcommand{\rII}{\mathrm{II}}

\title[Wave equation on $N_{3,2}$]{Sharp $L^p$-bounds for the wave equation on the free two-step Carnot group on three generators}

\author{Alessio Martini and Detlef M\"uller}

\address[A. Martini]{Dipartimento di Scienze Matematiche \\ Politecnico di Torino \\ Corso Duca degli Abruzzi, 24 \\ 10129 Torino \\ Italy}
\email{alessio.martini@polito.it}
\address[D. M\"uller]{Mathematisches Seminar \\ C.-A.-Universit\"at zu Kiel \\ Heinrich-Hecht-Platz 6 \\ 24118 Kiel \\ Germany}
\email{mueller@math.uni-kiel.de}


\begin{document}

\begin{abstract}
We present a short proof of the fact that the critical regularity index for $L^p$-bounds with loss of derivatives for the wave equation driven by the sub-Laplacian on the free two-step Carnot group $N_{3,2}$ on three generators is $d|1/2-1/p|$, where $d$ is the topological dimension of the group. The same proof extends to direct product groups $N_{3,2} \times \RR^n$.
\end{abstract}

\maketitle

\setcounter{section}{-1}
\section{Preliminary remark}

In the last few days, several papers have been posted on public repositories, which appear to include, among other things, the results discussed below. We are currently aware of the following works:
\begin{itemize}
\item Sheng-Chen Mao and Ye Zhang, \emph{Spectral multipliers and the wave equation on step-two Carnot groups}, \texttt{hexagon:2612.03800}, 18 December 2026;
\item Yunxiang Wang, Zhipeng Yang, and Hong-Wei Zhang, \emph{Sharp $L^p$ estimates for the wave equation on the free two-step group $N_{3,2}$}, \texttt{arXiv:2612.34772}, 21 December 2026;
\item Zhipeng Yang, \emph{Sharp spectral multiplier thresholds on two-step stratified Lie groups}, \texttt{arXiv:2612.37612}, 22 December 2026.
\end{itemize}
Due to this fast-developing situation, we thought it appropriate, for a matter of record, to make this short note (developed independently of the above works and without AI assistance) public as well, with the hope that its brevity might contribute to the understanding of the overall problem.

\section{Introduction}

Let $N_{3,2}$ be the free two-step nilpotent group on three generators. As in \cite{MM_N32}, we equip $N_{3,2}$ with its natural left-invariant Carnot group structure and denote by $\opL$ the corresponding sub-Laplacian. The main result in this note is the following spectrally localised $L^p$-estimate for the half-wave propagator associated with $\opL$, where $\Rpos$ denotes the open half-line $(0,\infty)$.

\begin{thm}\label{thm:main}
Let $\opL$ be the sub-Laplacian on the Carnot group $N_{3,2}$.
There exists a $\chi \in C^\infty_c(\Rpos)$ such that, for all $p \in [1,\infty]$,
\[
\|e^{\pm i\lambda \sqrt{\opL}} \chi(\opL) \|_{p \to p} \gtrsim_p \lambda^{6|1/2-1/p|} \quad\text{for } \lambda \gg 1.
\]
\end{thm}

As $\opL$ is homogeneous with respect to automorphic scalings of $G$,
\[
\|e^{\pm i\lambda \sqrt{\opL}} \chi(\opL) \|_{p \to p} = \|e^{\pm i\sqrt{\opL}} \chi(\opL/\lambda^2) \|_{p \to p}
\]
for all $\lambda > 0$. So, the above theorem shows in particular that the spectrally localised $L^p$-estimate of Miyachi--Peral type
\[
\|e^{\pm i\sqrt{\opL}} \chi(\opL/\lambda^2)\|_{p \to p} \lesssim_p \lambda^{(d-1)|1/p-1/2|} \quad\text{for } \lambda \gg 1
\]
fails on $G=N_{3,2}$, where $d = \dim G = 6$.

Notice that, by \cite[Proposition 2.1]{MM_N32} and interpolation, we know that the upper bound $\|e^{\pm i\lambda \sqrt{\opL}} \chi(\opL)\|_{p \to p} \lesssim_{p,\epsilon} \lambda^{6|1/2-1/p|+\epsilon}$ holds for any $\epsilon>0$, so the lower bound in Theorem \ref{thm:main} essentially optimal.

Indeed, if we define the multiplier and wave thresholds $\Mthr(\opL)$ and $\Wthr(\opL)$ associated with $\opL$ as in \cite{MM_wave}, then the above result, together with \cite{MM_N32}, shows that, for the sub-Laplacian $\opL$ on the free group $N_{3,2}$, we have $\Wthr(\opL) = \Mthr(\opL) = d/2$.

It is worth mentioning that the lower bounds
\begin{equation}\label{eq:thr}
\Wthr(\opL) \geq (d-1)/2, \qquad \Mthr(\opL) \geq d/2
\end{equation}
hold true whenever $\opL$ is a sub-Laplacian on a sub-Riemannian manifold of dimension $d$ \cite{MMNG}. Equalities in \eqref{eq:thr} hold for the Euclidean Laplacian on $\RR^d$ \cite{Miy,Per}, as well as elliptic Laplacians on compact $d$-manifolds \cite{SS,SSS}. For nonelliptic sub-Laplacians, the equality $\Mthr(\opL) = d/2$ has been proved in a number of instances, but the value of $\Wthr(\opL)$ has been determined only in relatively few cases: indeed, we know that $\Wthr(\opL) = (d-1)/2$ in the case of homogeneous left-invariant sub-Laplacians on M\'etivier groups \cite{MSt,MSe,MM_wave}, and also on direct products thereof \cite{MM_prod}.

As the inequalities
\[
\Wthr(\opL) \leq \Mthr(\opL) \leq \Wthr(\opL)+1/2
\]
hold true for the sub-Laplacian $\opL$ on any Carnot group (the latter inequality being due to a subordination argument \cite{Mu_ICM}), one could have expected, in comparison with the Euclidean case, the equality $\Wthr(\opL) = (d-1)/2$ to be true at least in the cases where $\Mthr(\opL) = d/2$. In these respects, the result in Theorem \ref{thm:main} that $\Wthr(\opL) = d/2$ for the sub-Laplacian on the group $N_{3,2}$ may come as a surprise, since we know that $\Mthr(\opL) = d/2$ there \cite{MM_N32}.

An important structural difference between $N_{3,2}$ and the aforementioned class of M\'etivier groups is that, for groups in the latter class, one has a strict inequality $\dim \lie{g}_2 < \dim \lie{g}_1$ between the dimensions of the first and second layers, while $\dim \lie{g}_1 = \dim\lie{g}_2 = 3$ in the case of $N_{3,2}$. The strict inequality $\dim \lie{g}_2 < \dim \lie{g}_1$, however, does not prevent per se the phenomenon shown by Theorem \ref{thm:main}. Indeed, a variation of its proof yields an analogous result for the direct product group $G = N_{3,2} \times \RR^n$, where $\dim\lie{g}_1 = 3+n$ and $\dim\lie{g}_2 = 3$, so $d = \dim G = 6+n$.

\begin{thm}\label{thm:main_prod}
Let $\opL$ be the sub-Laplacian on the Carnot group $N_{3,2} \times \RR^n$. 
There exists a $\chi \in C^\infty_c(\Rpos)$ such that, for all $p \in [1,\infty]$,
\[
\|e^{\pm i\lambda \sqrt{\opL}} \chi(\opL) \|_{p \to p} \gtrsim_p \lambda^{(6+n)|1/p-1/2|} \quad\text{for } \lambda \gg 1.
\]
\end{thm}

Again, by \cite[Proposition 3]{M_HR}, the above lower bound is essentially optimal, and we have $\Mthr(\opL) = \Wthr(\opL) = d/2$ for the sub-Laplacian on $N_{3,2} \times \RR^n$.

\bigskip

The proof of Theorem \ref{thm:main} is presented in Sections \ref{s:red} and \ref{s:stat} below. In Section \ref{s:prod} we shall briefly indicate the changes needed to prove Theorem \ref{thm:main_prod}.

\section{Reduction to an oscillatory integral estimate}\label{s:red}

Let $G = N_{3,2}$. Via the exponential map, we shall identify $G$ with its Lie algebra $\lie{g} = \lie{g}_1 \oplus \lie{g}_2$, which in turn is identified with $\RR^3 \times \RR^3$. We shall write $\bx = (x,u)$ for a point on $G \cong \RR^3 \times \RR^3$, and use $\bxi = (\xi,\mu)$ as notation for the corresponding dual (frequency) variable. In these coordinates, the group law on $G$ can be expressed as
\[
\bx \cdot_G \bx_* = \bx +\bx_* + \frac{1}{2} [\bx,\bx_*],
\]
where the Lie bracket is given by
\[
[\bx,\bx_*] = (0,x \wedge x_*),
\]
and $\wedge$ denotes the usual vector product in $\RR^3$. Moreover, Lebesgue measure is a left and right Haar measure on $G$.

The Euclidean inner product on $\RR^3$ determines an inner product on the first layer $\lie{g}_1$ of $\lie{g}$, and induces a left-invariant sub-Riemannian structure on $G$, making it into a Carnot group. We shall denote by $\opL$ the corresponding left-invariant sub-Laplacian on $G$.

For any $\mu \in \lie{g}_2^*$, we shall denote by $J_\mu$ the skew-symmetric endomorphism of $\lie{g}_1$ determined by
\[
\mu [x,x_*] = \langle J_\mu x,x_* \rangle \qquad \forall x,x_* \in \lie{g}_1.
\]
In the above coordinates, it is easily seen that
\[
J_\mu x = \mu \wedge x \qquad \forall \mu,x \in \RR^3.
\]
In particular, for any $\mu \in \RR^3 \setminus \{ 0 \}$, if we denote by $P_\mu^\parallel$ and $P_\mu^\perp$ the $\RR^3$-orthogonal projections onto the spaces $\RR \mu$ and $\mu^\perp$, i.e.,
\[
P_\mu^\parallel x = \frac{\mu \cdot x}{|\mu|^2} \mu, \qquad   P_\mu^\perp x = x - P_\mu^\parallel x,
\]
then $P_\mu^\parallel$ and $P_\mu^\perp$ are the eigenprojections of $-J_\mu^2$ and we can write
\[
-J_\mu^2 = |\mu|^2 P_\mu^\perp. 
\]

Let us write $D_x$ and $D_u$ for the vectors $(-i\partial_{x_1},\dots,-i\partial_{x_3})$ and $(-i\partial_{u_1},\dots,-i\partial_{u_3})$ of partial derivatives on $G \cong \RR^3 \times \RR^3$. We shall also write $D_{x_j}$ and $D_{u_j}$ for single components of those vectors, as well as $D_{\bx}$ for $(D_x,D_u)$.

It is known that $\opL$ and $D_u$ constitute a strongly commuting system of left-invariant self-adjoint operators on $L^2(G)$ and admit a joint functional calculus. In particular, for any bounded Borel function $F : [0,\infty) \times \RR^3 \to \CC$, the operator $F(\opL,D_u)$ is left-invariant and bounded on $L^2(G)$. By the Schwartz kernel theorem, we can then write $F(\opL,D_u)$ as a right-convolution operator with respect to the group convolution $*$ on $G$, namely,
\[
F(\opL,D_u) \phi = \phi * K_{F(\opL,D_u)}
\]
for an appropriate tempered distribution $K_{F(\opL,D_u)}$ on $G$. Under suitable regularity assumptions on $F$, the kernel $K_{F(\opL,D_u)}$ is actually a function on $G$, and one can even write an explicit formula for its Euclidean Fourier transform, in terms of Laguerre functions:
\begin{equation}\label{eq:kernel_formula}
K_{F(\opL,D_u)}(\bx) 
= \frac{2}{(2\pi)^6} \int_{\RR^6} \sum_{k \in \NN} F((2k+1)|\mu| + |P_\mu^\parallel \xi|^2,\mu) \,\ell_k(|P_\mu^\perp \xi|/|\mu|) \, e^{i \bxi \cdot \bx} \,d\bxi,
\end{equation}
where
\[
\ell_k(t) \defeq (-1)^k e^{-t} L_k^{(0)}(2t),
\qquad L_k^{(r)}(t) \defeq \frac{t^{-r} e^t}{k!} \left( \frac{d}{dt} \right)^k (t^{r+k} e^{-t})
\]
\cite[Proposition 3.1]{MM_N32}; in particular, $L_0^{(0)}$ is the constant $1$, and $\ell_0(t) = e^{-t}$.

Assume that $\chi \in C^\infty_c(\Rpos)$ is nonnegative, supported in $[2/3,3/2]$, and $\chi(1) = 1$.
If we apply the above formula \eqref{eq:kernel_formula} to
\[
F(s,\mu) = e^{i\lambda \sqrt{s}} \chi(s) \, \chi(\mu_3),
\]
where $\lambda \in \Rpos$, then we see that the summand in the right-hand side vanishes unless
\[
(2k+1)|\mu| + |P_\mu^\parallel \xi|^2 \leq 3/2, \quad 2/3 \leq \mu_3 \leq |\mu|,
\] 
thus also
\[
(2k+1) + \frac{|P_\mu^\parallel \xi|^2}{|\mu|} \leq 9/4.
\] 
This condition implies that $k=0$.
Thus, we conclude that
\[
K_{e^{i\lambda \sqrt{\opL}} \chi(\opL) \chi_1(D_{u_3})}(\bx) 
= \int_{\RR^6} e^{i \lambda A(\bxi)^{1/2}} \psi_\circ(\bxi) \, e^{i \bxi \cdot \bx} \,d\bxi,
\]
where
\begin{gather*}
A(\bxi) \defeq |\mu|+ |P_\mu^\parallel \xi|^2,\\
\psi_\circ(\bxi) \defeq \frac{2}{(2\pi)^6} \chi(A(\bxi)) \, \chi(\mu_3) \, e^{-|P_\mu^\perp \xi|^2/|\mu|};
\end{gather*}
in particular, $\psi_\circ \in L^1 \cap C^\infty(\RR^6)$ is nonnegative and satisfies
\[
\psi_\circ(0,(0,0,1)) = \frac{2}{(2\pi)^6} > 0.
\]

We shall write $\mu = (\mu',\mu_3)$, where $\mu' = (\mu_1,\mu_2)$, and use similar notation for the other variables $x,u,\xi$. We further consider nonnegative smooth cutoffs $\zeta_0 \in C^\infty(\RR)$, $\zeta_1 \in C^\infty_c(\Rpos)$, $\zeta_* \in C^\infty_c(\RR^2)$, and set
\[
F^{\zeta_0,\zeta_1,\zeta_*}(\bxi) = \zeta_0(\xi \cdot \mu/|\mu|) \, \zeta_1(\mu_3) \, \zeta_*(\mu'/\mu_3) \, \zeta_*(\xi').
\]
Then $F^{\zeta_0,\zeta_1,\zeta_*} \in C^\infty_c(\RR^6)$, so
the operator $F^{\zeta_0,\zeta_1,\zeta_*}(D_{\bx})$ is $L^1(\RR^6)$-bounded and  
\[
F^{\zeta_0,\zeta_1,\zeta_*}(D_{\bx}) K_{e^{i\lambda \sqrt{\opL}} \chi(\opL) \chi(D_{u_3})}(\bx) 
= \int_{\RR^6} e^{i \lambda A(\bxi)^{1/2}} F^{\zeta_0,\zeta_1,\zeta_*}(\bxi) \, \psi_\circ(\bxi) \, e^{i \bxi \cdot \bx} \,d\bxi.
\]

For convenience, we now rescale the space variables as follows: $\bx = \lambda \by$, where $\by = (y,v)$. Thus
\begin{equation}\label{eq:Klambda}
\begin{split}
K^{\zeta_0,\zeta_1,\zeta_*}_\lambda(\by) 
&\defeq F^{\zeta_0,\zeta_1,\zeta_*}(D_{\bx}) K_{e^{i\lambda \sqrt{\opL}} \chi(\opL) \chi(D_{u_3})}(\lambda\by) \\ 
&= \int_{\RR^6} e^{i \lambda (A(\bxi)^{1/2}+ \bxi \cdot \by)} F^{\zeta_0,\zeta_1,\zeta_*}(\bxi) \, \psi_\circ(\bxi)  \,d\bxi.
\end{split}
\end{equation}

Notice that $F^{\zeta_0,\zeta_1,\zeta_*}(D_{\bx})$ is $L^p$-bounded for all $p \in [1,\infty]$, as it is a Euclidean convolution operator with kernel in the Schwartz class. Moreover, if we take $\tilde\chi \in C^\infty_c(\Rpos)$ such that $\chi \tilde\chi = \chi$, then also $K_{\tilde\chi(\opL) \chi(D_{u_3})}$ is in the Schwartz class. Thus,
\[\begin{split}
\lambda^{6/p} \|K^{\zeta_0,\zeta_1,\zeta_*}_\lambda\|_p 
&= \| F^{\zeta_0,\zeta_1,\zeta_*}(D_{\bx}) K_{e^{i\lambda \sqrt{\opL}} \chi(\opL) \chi(D_{u_3})} \|_p \\
&\lesssim_{\zeta_0,\zeta_1,\zeta_*} \| K_{e^{i\lambda \sqrt{\opL}} \chi(\opL) \chi(D_{u_3})} \|_p \\
&= \| e^{i\lambda \sqrt{\opL}} \chi(\opL) K_{\tilde\chi(\opL) \chi(D_{u_3})}\|_{p} \\
&\lesssim_{\chi,p} \| e^{i\lambda \sqrt{\opL}} \chi(\opL) \|_{p \to p}.
\end{split}\]
In addition, as $\opL$ commutes with complex conjugation and $\chi$ is real-valued,
\[
\| e^{i\lambda \sqrt{\opL}} \chi(\opL) \|_{p \to p} = \| e^{-i\lambda \sqrt{\opL}} \chi(\opL) \|_{p \to p} = \| e^{i\lambda \sqrt{\opL}} \chi(\opL) \|_{p' \to p'},
\]
where $p'$ is the conjugate exponent to $p$. The proof of Theorem \ref{thm:main} is therefore reduced to that of the following estimate.

\begin{prp}\label{prp:oscill}
For appropriate choices of the cutoffs $\zeta_0,\zeta_1,\zeta_*$, there exists a set $W \subseteq G$ of positive measure such that
\begin{equation}\label{eq:lowerbd}
\inf_{\by \in W} |K^{\zeta_0,\zeta_1,\zeta_*}_\lambda(\by)| \gtrsim \lambda^{-6/2} \quad\text{for } \lambda \gg 1,
\end{equation}
and in particular, for all $p \in [1,\infty]$,
\[
\|K^{\zeta_0,\zeta_1,\zeta_*}_\lambda\|_p \gtrsim \lambda^{-6/2} \quad \text{for } \lambda \gg 1.
\]
\end{prp}

The proof of Proposition \ref{prp:oscill}, presented in the next section, makes use of the method of stationary phase, which we shall apply to the oscillatory integral \eqref{eq:Klambda} when $\by$ belongs to an appropriate subset of $\RR^6$ of positive measure. Before entering the proof, it is convenient to make a preliminary change of variables $\bxi \mapsto \bta \defeq (\xi',s,\nu,\mu_3)$ in the integral, where
\[
\nu \defeq \mu'/\mu_3, \qquad s \defeq \frac{\mu \cdot \xi}{|\mu|} = |\mu|^{-1} (\mu' \cdot \xi' + \mu_3 \, \xi_3).
\]
On a neighbourhood of the support of $F^{\zeta_0,\zeta_1,\zeta_*}$, this is a smooth change of variables, whose Jacobian determinant is
\[
\det \partial_{\bxi} \bta = \frac{1}{|\mu| \mu_3} = \frac{1}{\mu_3^2 (1+|\nu|^2)^{1/2}}; 
\]
thus, we can write
\begin{equation}\label{eq:Klambda_new}
K^{\zeta_0,\zeta_1,\zeta_*}_\lambda(\by) = \int_{\RR^6} e^{i\lambda \phi(\by;\bta)} \zeta_0(s) \, \zeta_1(\mu_3) \, \zeta_*(\nu) \, \zeta_*(\xi') \, \psi(\bta) \,d\bta,
\end{equation}
where
\begin{multline*}
\phi = \phi(\by;\bta) \defeq (\mu_3 (1+|\nu|^2)^{1/2} + s^2)^{1/2} \\
+ \xi' \cdot y' + y_3 (1+|\nu|^2)^{1/2} s - y_3 \nu \cdot \xi' + \mu_3 \nu \cdot v' + \mu_3 v_3,
\end{multline*}
while $\psi \in C^\infty(\RR^6)$ is given by
\[
\psi(\bta) = \mu_3^2 (1+|\nu|^2)^{1/2} \psi_\circ(\bxi(\bta))
\]
and satisfies
\begin{equation}\label{eq:psi_val}
\psi(0_{\RR^2},0,0_{\RR^2},1) = \psi_\circ(0_{\RR^3},(0_{\RR^2},1)) > 0.
\end{equation}

\section{Proof of the oscillatory integral estimate}\label{s:stat}

In order to apply the method of stationary phase to the oscillatory integral \eqref{eq:Klambda_new}, we look for critical points of the phase function $\phi(\by;\cdot)$, i.e., solutions $\bta = \bta(\by)$ of the equation $\nabla_{\bta} \phi(\by;\bta) = 0$.

\begin{lem}\label{lem:critpts}
Under the assumption that
\[
y_3 > 0, \quad |y|<1, \quad y\cdot v < 0,
\]
we can find a unique critical point $\bta^{\mathrm{cr}} = ((\xi')^\crt,s^\crt,\nu^\crt,\mu_3^\crt)$ for $\phi$, given by
\begin{align}
(\xi')^\crt &= \frac{(3|y|^2-1) y'}{4 |y| y \cdot v} + \frac{|y| (1-|y|^2) v'}{4 (y\cdot v)^2}, \label{eq:crt_xip} \\
s^\crt &= \frac{|y|^2}{2y \cdot v}, \label{eq:crt_s} \\
\nu^\crt &= \frac{y'}{y_3}, \label{eq:crt_nu} \\
\mu_3^\crt &= \frac{y_3|y| (1-|y|^2) }{4 (y \cdot v)^2}. \label{eq:crt_mu3}
\end{align}
In addition, the Hessian determinant of $\phi$ at the critical point is given by
\begin{equation}\label{eq:hessian}
\det \partial_{\bta} \nabla_{\bta} \phi|_{\bta = \bta^\crt} = - 4 \frac{y_3^2}{|y|^2} (y\cdot v)^4.
\end{equation}
\end{lem}
\begin{proof}
We compute the gradient $\nabla_{\bta} \phi$ of $\phi$ with respect to the frequency variables $\bta = (\xi',s,\nu,\mu_3)$:
\begin{equation}\label{eq:nablaphi}
\begin{aligned}
\nabla_{\xi'} \phi &= y' - y_3 \nu,\\
\nabla_s \phi &= \frac{s}{(\mu_3 (1+|\nu|^2)^{1/2} + s^2)^{1/2}} + y_3 (1+|\nu|^2)^{1/2},\\
\nabla_\nu \phi &= \frac{\mu_3 \nu}{2 (\mu_3 (1+|\nu|^2)^{1/2} + s^2)^{1/2}  (1+|\nu|^2)^{1/2}} + \frac{y_3 s \nu}{(1+|\nu|^2)^{1/2}} -y_3 \xi' + \mu_3 v',\\
\nabla_{\mu_3} \phi &= \frac{(1+|\nu|^2)^{1/2}}{2 (\mu_3 (1+|\nu|^2)^{1/2} + s^2)^{1/2}} + \nu \cdot v' + v_3.
\end{aligned}
\end{equation}
As $y_3 > 0$, from the first equation in \eqref{eq:nablaphi} we deduce the expression \eqref{eq:crt_nu}, which also implies
that
\begin{equation}\label{eq:1nucr}
(1+|\nu^\crt|^2)^{1/2} = \frac{|y|}{y_3}.
\end{equation}
Substituting in the second and fourth equations in \eqref{eq:nablaphi}, and multiplying the latter by $y_3$, gives
\begin{equation}\label{eq:grad_sub}
\begin{aligned}
\frac{s^\crt}{(\mu_3^\crt |y|/y_3 + (s^\crt)^2)^{1/2}} + |y| &= 0,\\
\frac{|y|}{2 (\mu_3^\crt |y|/y_3 + (s^\crt)^2)^{1/2}}  + y \cdot v &= 0.
\end{aligned}
\end{equation}
From the first equation in \eqref{eq:grad_sub}, under the assumption $|y|<1$, we obtain that
\begin{equation}\label{eq:smu3}
(s^\crt)^2  = \frac{\mu_3^\crt |y|^{3}}{y_3 (1-|y|^2)}, \quad\text{hence}\quad \mu_3^\crt |y|/y_3 + (s^\crt)^2 = \frac{\mu_3^\crt |y|}{y_3 (1-|y|^2)}
\end{equation}
and plugging these expressions into the second equation of \eqref{eq:grad_sub} then gives
\[
\frac{y_3^{1/2} |y|^{1/2} (1-|y|^2)^{1/2}}{2 (\mu_3^\crt)^{1/2}}  + y \cdot v = 0.
\]
As $y_3>0$ and $y \cdot v < 0$, we can now solve for $\mu_3^\crt$ and obtain \eqref{eq:crt_mu3}. Notice now that, by \eqref{eq:grad_sub}, we must have $s^\crt<0$; so from \eqref{eq:crt_mu3} and \eqref{eq:smu3} we also deduce \eqref{eq:crt_s}. In particular,
\begin{equation}\label{eq:symbcr}
\mu_3^\crt (1+|\nu^\crt|^2)^{1/2} + (s^\crt)^2 = \mu_3^\crt |y|/y_3 + (s^\crt)^2 = \frac{|y|^2}{4 (y\cdot v)^2}.
\end{equation}
The third equation in \eqref{eq:nablaphi} finally gives that
\[
-\frac{y_3 (1-|y|^2) y'}{4 |y| y \cdot v}+\frac{y_3 |y| y'}{2 y \cdot v} - y_3 (\xi')^\crt + \frac{y_3 |y| (1-|y|^2) v'}{4 (y\cdot v)^2} = 0,
\]
whence we deduce \eqref{eq:crt_xip}.

For the Hessian of $\phi$, from \eqref{eq:nablaphi} we immediately see that $\nabla_{\xi'} \phi$ only depends on $\nu$ and $\partial_\nu \nabla_{\xi'} \phi = -y_3 I$, so
\[
\partial_{\bta} \nabla_{\bta} \phi = \begin{pmatrix}
0 & 0 & - y_3 I & 0 \\
0 & \partial_s \nabla_s \phi & \partial_\nu \nabla_s \phi & \partial_{\mu_3} \nabla_s \phi \\
-y_3 I & \partial_s \nabla_\nu \phi & \partial_\nu \nabla_\nu \phi & \partial_{\mu_3} \nabla_\nu \phi \\
0 & \partial_s \nabla_{\mu_3} \phi & \partial_\nu \nabla_{\mu_3} \phi & \partial_{\mu_3} \nabla_{\mu_3} \phi
\end{pmatrix},
\]
thus showing that
\[
\det \partial_{\bta} \nabla_{\bta} \phi = y_3^4 \det \begin{pmatrix}
\partial_s \nabla_s \phi & \partial_{\mu_3} \nabla_s \phi \\
\partial_s \nabla_{\mu_3} \phi & \partial_{\mu_3} \nabla_{\mu_3} \phi
\end{pmatrix}.
\]
Moreover, from \eqref{eq:nablaphi} we easily deduce that
\begin{align*}
\partial_s \nabla_s \phi &= \frac{\mu_3 (1+|\nu|^2)^{1/2}}{(\mu_3 (1+|\nu|^2)^{1/2} + s^2)^{3/2}},\\
\partial_{\mu_3} \nabla_s \phi &= -\frac{s(1+|\nu|^2)^{1/2}}{2(\mu_3 (1+|\nu|^2)^{1/2} + s^2)^{3/2}},\\
\partial_{\mu_3} \nabla_{\mu_3} \phi &= -\frac{1+|\nu|^2}{4 (\mu_3 (1+|\nu|^2)^{1/2} + s^2)^{3/2}},
\end{align*}
whence
\[\begin{split}
\det \begin{pmatrix}
\partial_s \nabla_s \phi & \partial_{\mu_3} \nabla_s \phi \\
\partial_s \nabla_{\mu_3} \phi & \partial_{\mu_3} \nabla_{\mu_3} \phi
\end{pmatrix} 
&= \frac{1+|\nu|^2}{4 (\mu_3 (1+|\nu|^2)^{1/2} + s^2)^3}
\det \begin{pmatrix}
\mu_3 (1+|\nu|^2)^{1/2} & s \\ s & -1
\end{pmatrix} \\
&= -\frac{1+|\nu|^2}{4 (\mu_3 (1+|\nu|^2)^{1/2} + s^2)^2}
\end{split}\]
and consequently
\[
\det \partial_{\bta} \nabla_{\bta} \phi = - y_3^4 \frac{1+|\nu|^2}{4 (\mu_3 (1+|\nu|^2)^{1/2} + s^2)^2}.
\]
In light of \eqref{eq:1nucr} and \eqref{eq:symbcr}, evaluation at $\bta=\bta^\crt$ finally gives \eqref{eq:hessian}.
\end{proof}

In particular, if we take $y_3 \in (0,1)$, $y' = v' = 0$ and $v_3 = -1/2$, then $|y| = y_3$ and $2 v \cdot y = -y_3$, so the formulas for the critical points in Lemma \ref{lem:critpts} reduce to
\begin{equation}\label{eq:crt_zero}
(\xi')^\crt = 0,  \quad 
s^\crt = -y_3,  \quad
\nu^\crt = 0,  \quad
\mu_3^\crt = 1-y_3^2,
\end{equation}
while
\begin{equation}\label{eq:hess_zero}
\det \partial_{\bta} \nabla_{\bta} \phi|_{\bta = \bta^\crt}
= - y_3^{4}/4.
\end{equation}
Now, by \eqref{eq:psi_val} and continuity, we can find $t \in (0,1)$ sufficiently small, so that
\[
\psi(0_{\RR^2},-t,0_{\RR^2},1-t^2) \simeq \psi(0_{\RR^2},0,0_{\RR^2},1) \simeq 1.
\]
Thus, if we set $\by^\circ \defeq (0_{\RR^2},t,0_{\RR^2},-1/2)$, then $\bta^\crt(\by^\circ) = (0_{\RR^2},-t,0_{\RR^2},1-t^2)$, so we can find a neighbourhood $U$ of $\by^\circ$ so that, for any $\by \in U$, we have
\begin{equation}\label{eq:psi_critval}
\psi(\bta^\crt(\by)) \simeq \psi(0_{\RR^2},-t,0_{\RR^2},1-t^2) \simeq 1
\end{equation}
and
\begin{equation}\label{eq:hess_critval}
- \det \partial_{\bta} \nabla_{\bta} \phi|_{\bta = \bta^{\crt}(\by)} \simeq t^{4} \simeq 1.
\end{equation}

As a consequence, if we choose $\zeta_0 \in C^\infty_c(\RR)$, $\zeta_1 \in C^\infty_c(\Rpos)$ and $\zeta_* \in C^\infty_c(\RR^2)$ supported in sufficiently small neighbourhoods of $-t$, $1-t^2$ and $0$ respectively, 
then we can apply the method of stationary phase 
\cite[Theorem 7.7.6]{H} to the oscillatory integral \eqref{eq:Klambda_new} and deduce that
\begin{multline*}
K^{\zeta_0,\zeta_1,\zeta_*}_\lambda(\by) = C\lambda^{-6/2} \left|\det \partial_{\bta} \nabla_{\bta} \phi|_{\bta = \bta^\crt(\by)}\right|^{-1/2} e^{i \lambda \phi(\by;\bta^\crt(\by))} \\
\times \zeta_0(s^\crt(\by)) \, \zeta_1(\mu_3^\crt(\by)) \, \zeta_*(\nu^\crt(\by)) \, \zeta_*((\xi')^\crt(\by)) \, \psi(\bta^\crt(\by)) 
+ O(\lambda^{-8/2})
\end{multline*}
as $\lambda \to +\infty$, provided $\by$ lies in a sufficiently small neighbourhood $V \subseteq U$ of $\by^\circ$. 
If in addition we assume that 
\[
\zeta_0(-t) = \zeta_1(1-t^2) = \zeta_*(0) = 1, 
\]
then, by continuity, we may also ensure that
\[
\zeta_0(s^\crt(\by)) \, \zeta_1(\mu_3^\crt(\by)) \, \zeta_*(\nu^\crt(\by)) \, \zeta_*((\xi')^\crt(\by)) \simeq 1
\]
whenever $\by$ ranges in a sufficiently small neighbourhood $W \subseteq V$ of $\by^\circ$.
Therefore, under the above conditions,
\[
|K^{\zeta_0,\zeta_1,\zeta_*}_\lambda(\by)| \simeq \lambda^{-6/2}
\]
for $\by \in W$ and $\lambda \gg 1$,
thus proving that indeed \eqref{eq:lowerbd} holds true.

\section{The direct product case}\label{s:prod}

Here we briefly indicate the changes needed to the above argument in order to obtain a proof of Theorem \ref{thm:main_prod} for the sub-Laplacian $\opL$ on the Carnot group $G = N_{3,2} \times \RR^n$ for some $n \in \NN \setminus \{0\}$.

In exponential coordinates, we can identify $G \cong \RR^{3+n}_{x} \times \RR^{3}_u$, and we split the first-layer coordinates as $x = (x_\rI,x_\rII)$ where $x_\rI \in \RR^3$ and $x_\rII \in \RR^n$. Then
\[
[\bx,\bx_*] = (0,x_\rI \wedge (x_*)_\rI)
\]
and
\[
J_\mu x = J_\mu (x_\rI,x_\rII) = (\mu \wedge x_\rI,0).
\]
From \cite[Proposition 4]{M_HR} we then derive the analogue of the kernel formula \eqref{eq:kernel_formula}, namely
\begin{multline*}
K_{F(\opL,D_u)}(\bx) \\
= \frac{2}{(2\pi)^{6+n}} \int_{\RR^{6+n}} \sum_{k \in \NN} F((2k+1)|\mu| + |P_\mu^\parallel \xi_\rI|^2+|\xi_\rII|^2,\mu) \,\ell_k(|P_\mu^\perp \xi_\rI|/|\mu|) \, e^{i \bxi \cdot \bx} \,d\bxi.
\end{multline*}

Starting from this formula, one can closely follow the argument presented in Section \ref{s:red} in order to reduce the proof of Theorem \ref{thm:main_prod} to that of the estimate
\[
\inf_{\by \in W} |K_\lambda^{\zeta_0,\zeta_1,\zeta_*,\zeta_\bullet}(\by)| \gtrsim \lambda^{-(6+n)/2} \quad\text{for } \lambda \gg 1,
\]
on a set $W$ of positive measure, for an oscillatory integral analogous to \eqref{eq:Klambda_new}, namely
\[
K^{\zeta_0,\zeta_1,\zeta_*,\zeta_\bullet}_\lambda(\by) \defeq \int_{\RR^{6+n}} e^{i\lambda \phi(\by;\bta)} \zeta_0(s) \, \zeta_1(\mu_3) \, \zeta_*(\nu) \, \zeta_*(\xi'_\rI) \, \zeta_\bullet(\xi_\rII) \, \psi(\bta) \,d\bta,
\]
where $\bta = (\xi_\rI',s,\xi_\rII,\nu,\mu_3)$ is the new frequency variable, $\psi \in C^\infty(\RR^{6+n})$ satisfies $\psi(0,0,0,0,1) > 0$, while the phase function is given by
\begin{multline*}
\phi = \phi(\by;\bta) \defeq (\mu_3 (1+|\nu|^2)^{1/2} + s^2 + |\xi_\rII|^2)^{1/2} \\
+ \xi_\rI' \cdot y_\rI' + y_{\rI,3} (1+|\nu|^2)^{1/2} s - y_{\rI,3} \nu \cdot \xi_\rI' + y_\rII \cdot \xi_\rII + \mu_3 \nu \cdot v' + \mu_3 v_3,
\end{multline*}
and $\zeta_0 \in C^\infty_c(\RR)$, $\zeta_1 \in C^\infty_c(\Rpos)$, $\zeta_* \in C^\infty_c(\RR^2)$, $\zeta_\bullet \in C^\infty_c(\RR^n)$ are suitable cutoffs.

Much as in the proof of Lemma \ref{lem:critpts}, one can then show that, under the conditions
\[
y_{\rI,3} > 0, \quad |y|^2 < 1, \quad v \cdot y_\rI < 0
\]
the phase function $\phi$ has a single nondegenerate critical point $\bta^\crt = \bta^\crt(\by)$. As a matter of fact, if one takes
\begin{equation}\label{eq:simp_crit_y}
y_{\rI}' = v' = 0, \quad y_{\rII} = 0, \quad v_3 = -1/2, \quad y_{\rI,3} \in (0,1),
\end{equation}
then
\[
(\xi_\rI')^\crt = 0, \quad s^\crt = - y_{\rI,3}, \quad \xi_{\rII}^\crt = 0, \quad \nu^\crt = 0, \quad \mu_3^\crt = 1-y_{\rI,3}^2,
\]
while
\[
\det \partial_{\bta} \nabla_{\bta} \phi|_{\bta =\bta^\crt} =- y_{I,3}^4 / 4.
\]

Indeed, it is easily checked that, under the assumptions \eqref{eq:simp_crit_y} on $\by$, one has 
\[
\nabla_{\xi_\rII} \phi = (\mu_3 (1+|\nu|^2)^{1/2} + s^2 + |\xi_\rII|^2)^{-1/2} \xi_\rII,
\]
so $\xi_{\rII} = 0$ at critical points; after the substitution $\xi_\rII = 0$, the phase reduces to that already studied in Section \ref{s:stat} (with $y_3$ and $\xi'$ relabelled as $y_{\rI,3}$ and $\xi_\rI'$), thus the expressions for the other components of $\bta^\crt$ are the same as in \eqref{eq:crt_zero}. In a similar way, one sees that
\[
\partial_{\xi_\rII} \nabla_{\xi_\rII}|_{\bta=\bta^\crt} = I,
\]
while $\partial_{(\xi_\rI',s,\nu,\mu_3)}\nabla_{\xi_\rII} \phi$ vanishes at $\xi_\rII = 0$; thus, the determinant of the full Hessian $\det \partial_{\bta} \nabla_{\bta} \phi$ at the critical point $\bta = \bta^\crt$ is the same as that of the partial Hessian $\partial_{(\xi_\rI',s,\nu,\mu_3)}\nabla_{(\xi_\rI',s,\nu,\mu_3)} \phi$, and we obtain the same expression as in \eqref{eq:hess_zero}.

We can now follow almost verbatim the argument at the end of Section \ref{s:stat}, in order to choose suitable cutoffs $\zeta_0,\zeta_1,\zeta_*,\zeta_\bullet$ and apply the method of stationary phase to deduce the desired bound.

\end{document}